\documentclass[11pt]{article}
\usepackage[margin=1in]{geometry}
\usepackage{amsmath}
\usepackage{amsfonts}
\usepackage{color}
\usepackage{latexsym}

\usepackage{subcaption}
\usepackage{float}
\usepackage{array}
\usepackage{hyperref}
\usepackage{mathtools}
\usepackage{amssymb,amsthm}
\theoremstyle{definition}

\usepackage[numbers,sort&compress]{natbib}

\usepackage{amsmath}
\usepackage{amsfonts}
\usepackage{latexsym}
\usepackage{amssymb}

\newtheorem{thm}{Theorem}[section]
\newtheorem{theorem}[thm]{Theorem}

\newtheorem{lemma}[thm]{Lemma}

\newtheorem{proposition}[thm]{Proposition}

\newtheorem{corollary}[thm]{Corollary}
\newtheorem{definition}[thm]{Definition}

\newtheorem{remark}[thm]{Remark}

\newcommand{\beq}{\begin{equation}}
\newcommand{\eeq}{\end{equation}}
\newcommand{\beqa}{\begin{eqnarray}}
\newcommand{\eeqa}{\end{eqnarray}}
\newcommand{\beqas}{\begin{eqnarray*}}
\newcommand{\eeqas}{\end{eqnarray*}}
\newcommand{\bi}{\begin{itemize}}
\newcommand{\ei}{\end{itemize}}

\newcommand{\R}{\mathbb{R}}
\newcommand{\E}{\mathbb{E}}

\newcommand{\cM}{{\cal M}}

\newcommand{\la}{\langle\,}
\newcommand{\ra}{\,\rangle}
\def\iff{\Leftrightarrow}

\newcommand{\D}{\mathrm{d}}
\newcommand{\cW}{\mathcal{W}}
\newcommand{\KL}{\mathsf{KL}}
\newcommand{\Ent}{\operatorname{Ent}}

\newcommand{\sfF}{\mathsf{F}}
\newcommand{\sfB}{\mathsf{B}}

\newcommand{\dvert}{\mathbin{\|}}
\newcommand{\FI}{\mathsf{FI}}

\newcommand{\p}{\partial}
\newcommand{\N}{\mathbb{N}}
\newcommand{\G}{\mathcal{G}}

\newcommand{\eps}{\epsilon}
\newcommand{\raa}{\rightarrow}
\newcommand{\Ff}{\mathcal{F}}
\DeclareMathOperator{\id}{I}
\DeclareMathOperator{\LSI}{LSI}

\renewcommand{\P}{\mathcal{P}}

\DeclareMathOperator{\divv}{div}

\DeclareMathOperator*{\argmax}{arg\,max}
\DeclareMathOperator*{\argmin}{arg\,min}

\begin{document}
	\title{Dual Convergence Analysis of  Wasserstein Variational Schemes via Hypercontractivity}
	\date{December 10, 2026}
	\author{Aryan Dugar\thanks{
			Department of Mathematics, University of Rochester, Rochester, NY 14620 (email: {\tt adugar1@ur.rochester.edu}).}
		\and
		Jiaming Liang \thanks{Goergen Institute for Data Science and Artificial Intelligence (GIDS-AI) and Department of Computer Science, University of Rochester, Rochester, NY 14620 (email: {\tt jiaming.liang@rochester.edu}). This work was partially supported by AFOSR grant FA9550-25-1-0182.
		}
	}
	\maketitle
	\begin{abstract}
		
		We develop dual formulations and convergence analyses for two variational schemes on Wasserstein space: the Jordan-Kinderlehrer-Otto (JKO) scheme for relative entropy and the proximal sampler. 
		For the JKO scheme, we derive a dual maximization problem involving the Hopf-Lax semigroup and characterize its optimizer in terms of Kantorovich potentials. 
		For the proximal sampler, we first establish a variational interpretation as alternating reverse Kullback-Leibler projections and then derive a corresponding dual scheme based on alternating log-conditional expectations. 
		Our dual convergence analyses rely on a general hypercontractivity result for time-dependent reference measures, which we specialize to the Hopf-Lax and forward and backward heat semigroups.
		Under a logarithmic Sobolev inequality, we recover the known relative entropy contraction rates directly from the dual formulations, independently of their primal analyses. 
		
		{\bf Key words.} Wasserstein space, primal-dual correspondence, JKO scheme, proximal sampler, hypercontractivity, entropy contraction. 
		
		{\bf AMS subject classifications.} 
		49Q22, 49N15, 26D10, 65C05, 60E15.
		
	\end{abstract}
	
	\section{Introduction}

	In this paper, we are interested in providing dual contraction analyses for variational schemes on Wasserstein space. Our interest stems from the diverse interplay between optimization on one hand, and problems in statistical learning on the other. For example, in the seminal paper \cite{jordan_variational_1998} in sampling, it was shown that the Fokker-Planck equation for overdamped Langevin dynamics determines the gradient flow for relative entropy in Wasserstein space. Furthermore, perceiving the minimization of relative entropy as a composite optimization problem has led to discretizations of this flow motivated by optimization \cite{wibisono2018}. These developments can be understood via the elegant framework of Otto calculus \cite{otto2001}, which endows the Wasserstein space with a formal Riemannian structure: the outcome includes infinite-dimensional versions of tangent spaces, geodesics and gradients. This has applications across various domains, e.g., in variational inference
	\cite{lambert2023,diao2023,arnese2026}, analysis of neural networks \cite{chizat2018}, and generative modelling \cite{liutkus2019}.
	
	Given this rich interaction between optimization and statistical learning, it is useful to import tools and techniques from convex analysis and optimization to the Wasserstein space. For smooth and Riemannian manifolds, such generalizations abound, and we refer the interested readers to \cite{boumal2023} for an overview. Since the Wasserstein space (over Euclidean space) is not finite-dimensional, those constructions cannot always be specialized to it. Nonetheless, various notions have been introduced and utilized in the literature, ranging from (generalized) geodesic convexity and smoothness \cite{mccann1997}, \cite{AGS}, and proximal operators and Moreau-Yosida approximations \cite{jordan_variational_1998,carlen2013} to more recently, Bregman divergences \cite{li2025}. Recently, the work in \cite{lanzetti2025,lanzetti2026}
	explicitly considers and develops notions of convex analysis on Wasserstein space. Several algorithms have also been lifted to Wasserstein space, such as forward-backward methods \cite{salim2021}, mirror descent and preconditioned gradient descent \cite{bonet}. Importantly, the lifting of these Euclidean constructions can inform design of algorithms and facilitate their analyses. 
	\paragraph{Contributions.} In this paper, our focus will be on developing equivalent dual variational problems, algorithms, and convergence analyses for certain algorithms given by variational schemes on the Wasserstein space. In particular, we maintain that $\pi \propto e^{-f}$ satisfies logarithmic Sobolev inequality (LSI) with parameter $\alpha>0$, as in \eqref{eq:LSI-ent}. We will carry out this program for the Jordan-Kinderlehrer-Otto (JKO) scheme for relative entropy, which is the Wasserstein proximal algorithm \cite{jordan_variational_1998},
	\begin{equation}\label{eq:jko-intro}
		\rho_{k+1} \in \argmin_{\rho \in \P(\R^d)} \left\{ \KL(\rho\dvert\pi) + \frac{1}{2\eta} \cW_2^2(\rho,\rho_k) \right\},
	\end{equation}
	and the proximal sampler \cite{lee2021,chen2022},
	\[
	\rho_k^Y = \argmin_{\rho \in \P(\R^d)} \cW_{2,2\eta}^2(\rho_k^X,\rho), \quad
	\rho_{k+1}^X = \argmin_{\rho \in \P(\R^d)}  \left\{ \int f(x) \D \rho(x) + \cW_{2,2\eta}^2(\rho_k^X,\rho)\right\},
	\]
	where $\cW_2^2$ and $\KL(\rho \dvert \pi)$  are the $2$-Wasserstein distance and relative entropy (see Section \ref{sec:prelim}), and $\cW_{2,2\eta}^2(\mu,\nu)$ is the entropy-regularised $2$-Wasserstein distance, given generally for $\eps>0$ by,
	\[
	\cW_{2,\eps}^2(\mu,\nu) := \inf_{\pi \in \Pi(\mu,\nu)} \left\{ \int \|x-y\|^2 \D \pi(x,y) + \eps \int \log \D \pi \cdot \D \pi \right\}.
	\]

	We first provide primal analyses of these algorithms, recovering linear convergence rates provided in 
	\cite{zhu2025convergence} for JKO (Theorem \ref{thm:jko-primal-cont}) and  \cite{chen2022} for the proximal sampler (Theorem \ref{thm:jko-primal-cont}). Thereafter, we present our main results concerning the dual analyses, in which our key step is to use the hypercontractivity of the Hamilton-Jacobi semigroup (for the dual JKO scheme) and of the forward and backward heat semigroup (for the dual proximal sampler scheme) to obtain the one-step decay (Theorems \ref{thm:jko-dual-cont}, \ref{thm:ps-dual-cont}). 
	
	\paragraph{Primal-dual pairs in Euclidean optimization.} 
	In Euclidean optimization, the notion of duality is essential across contexts. It can provide an equivalent optimization problem, algorithm, and convergence analysis, leading to novel connections between optimization algorithms, simplifications of convergence proofs, and development of new algorithms. We provide some examples of this now. In the context of composite optimization, \cite{bach2015duality} showed the equivalence between mirror descent and generalized conditional gradient algorithms (GCG). The equivalence of alternating direction method of multipliers (ADMM) and Dykstra's algorithm was shown in \cite{tibshiraniDykstraAlgorithmADMM2017}. More recently, connections between primal-dual cutting plane method and GCG were shown by \cite{fersztand2024proximal, liang2025primal}, with the latter work using it to develop new variants of these algorithms. In \cite{burns2026}, an accelerated averaging method for composite optimization was developed and its correspondence to the gradient extrapolation method was demonstrated. One of our motivations is to extend the strength of this connection to variational schemes on the Wasserstein space.
	
	\paragraph{Primal-dual correspondences in statistics and optimal transport.}
	Primal-dual correspondence exists for certain variational schemes and algorithms in statistics and optimal transport. A simple example consists of the maximum entropy problem. With a prescribed moment vector $\hat\mu := (\hat\mu_a)_{a \in \mathcal{I}} \in \R^{|\mathcal{I}|}$ and sufficient statistics $\phi :=\{ \phi_a:\R^d \raa \R\}_{a \in \mathcal{I}}$, it writes as,
	\[
	m:=\sup_p -H(p\dvert \nu), \quad \text{s.t. }E_p (\phi_a) = \hat{\mu}_a \text{ for }a \in \mathcal{I}.
	\]
	Let $A(\theta) := \log \int e^{\la \theta,\phi(x) \ra} \D\nu(x)$, with domain $\Omega := \{ \theta \in \R^{|\mathcal{I}|}:A(\theta) < \infty\}$ . Then, under suitable assumptions, we have strong duality,
	\[ 
	m \equiv \inf_{\theta \in \Omega} \{ A(\theta) - \la \theta, \hat{\mu} \ra \},
	\]
	and the optimizers $p_*$ and $\theta_*$ are related via,
	\[ p_*(\D x) = e^{\la \theta_*, \phi(x) \ra - A(\theta_*)} \nu(\D x), \quad \nabla A(\theta_*) = \hat{\mu}. \]
	We refer the interested reader to \cite{wainwright2008} for further details.
	
	In the context of optimal transport, the primal-dual interplay has been well-studied for the Sinkhorn algorithm,
	proposed by \cite{cuturiSinkhornDistancesLightspeed2013} to approximate the minimizing coupling for the following entropy-regularized Wasserstein distance,
	\[
	\hat{\pi} \in \argmin_{\pi \in \Pi(\mu,\nu)} \left\{ \int \|x-y\|^2 \D \pi(x,y) + \eps H(\pi \dvert \mu \otimes \nu) \right\} 
	= \argmin_{\pi \in \Pi(\mu,\nu)} \left\{ \KL(\pi \dvert R ) \right\},
	\]
	where $\D R(x,y) \propto g_\eta(x-y) \D (\mu \otimes \nu)(x,y)$. The latter formulation in terms of $\KL$-projection yields the so-called static Schrödinger bridge problem \cite{schrodinger_sur_1932,EOT}; it motivates the primal Sinkhorn algorithm, which is given as alternating projection over marginals,
	\[
	\pi_{2k} \in \argmin_{\pi \in \Pi(\cdot,\nu)} \KL(\pi \dvert \pi_{2k-1}), \quad \pi_{2k+1} \in \argmin_{\pi \in \Pi(\mu,\cdot)} \KL(\pi \dvert \pi_{2k}),
	\]
	whereas the dual is given as coordinate ascent for the dual objective, $G(\varphi,\psi) \coloneqq \int \varphi \D \mu + \int \psi \D \nu - \int e^{\varphi + \psi} \D R +1 $,
	\[
	\psi_k \in \argmax G(\varphi_k,\cdot), \quad \varphi_{k+1} \in \argmax G(\cdot,\psi_k).
	\]
	These are related via,
	\[
	\D \pi_{2k-1} = e^{\varphi_k + \psi_{k-1}} \D R, \quad \D \pi_{2k} = e^{\varphi_k + \psi_k} \D R.
	\]
	The primal-dual correspondence is important for convergence analysis of the algorithm: indeed, several proofs for the Sinkhorn algorithm have been developed, with varying degrees of generality and for different objective functions 
	\cite{chizat2025,ghosal2025,conforti2026}. Some proofs have been inspired by ideas from optimization:  \cite{carlier_linear_2022} provides a linear convergence proof of the dual objective from an optimization perspective under a bounded cost assumption; \cite{aubin-frankowski} provide a mirror descent perspective for the primal algorithm to yield convergence for marginal entropy. 
	
	\paragraph{Hypercontractivity.} Roughly speaking, hypercontractivity of an evolution semigroup refers to improved integrability for large time \cite{bakry_analysis_2014}. Its relation with functional inequalities goes back to~\cite{gross1975}, who demonstrated its equivalence with a logarathmic Sobolev inequality of the stationary measure. The same program was carried out for solutions to Hamilton-Jacobi equations in \cite{bobkov_hypercontractivity_2001}. In our analysis, we additionally require hypercontractivity of non-symmetric Markov semigroups: this is provided by a general hypercontractivity lemma in Section \ref{sec:hyp-lemma} that is later specialized to cases of our interest. The use of hypercontractivity of a Markov operator to obtain a strong data processing inequality is well-known in information theory and was established by \cite{ahlswede1976}; in the present work, we show this for Gaussian-type channels in the analysis of proximal sampler.

	\paragraph{Outline.} We now provide an outline of the paper. In Section \ref{sec:prelim}, we present our notation and useful background on properties of entropy, and optimal transport. In Section~\ref{sec:hyp-lemma}, we present our general hypercontractivity lemma.  Section \ref{sec:JKO} is split into the primal analysis (Section~\ref{sec:JKO-primal}), dual analysis (Section \ref{sec:jko-dual}) and their correspondence (Section \ref{sec:jko-corr}). Similarly, section \ref{sec:ps} is split into the primal analysis (Section \ref{sec:ps-primal}), dual analysis (Section \ref{sec:ps-dual}) and their correspondence (Section~\ref{sec:ps-corr}). 
	
	\section{Preliminaries}\label{sec:prelim} 
	For some Euclidean space $\R^d$, $\lambda_d$ denotes Lebesgue measure on $\R^d$. The space $\P(\R^d)$ is defined to consist of Borel probability measures on $\R^d$ with finite second moment, and $\P^{ac}(\R^d)$ is defined as the subset of $\P(\R^d)$ that is absolutely continuous with respect to $\lambda_d$.
	
	Given measures $\mu,\nu \in \P(\R^d)$, we denote the set of couplings $\Pi(\mu,\nu) \coloneqq \{ \pi \in P(\R^d \times \R^d): \pi_X = \mu, \pi_Y = \nu \}$, where $\pi_X$ denotes the $x$-marginal of $\pi$ and similarly for $\pi_Y$. For $t > 0$, $g_{t}(x) \propto \exp(\frac{-\|x\|^2}{2t})$ denotes the normalized density (with respect to $\lambda_d$) of a centered, isotropic gaussian with covariance $t \id_d$ on $\R^d$.
	\subsection{Relative entropy}
	
	For $\rho,\pi \in \P(\R^d)$, the relative entropy of $\rho$
	with respect to $\pi$ is defined as
	\begin{equation}\label{def:KL}
		\KL(\rho \dvert\pi)
		\coloneqq
		\begin{cases}
			\displaystyle
			\int \log \frac{\D\rho}{\D\pi} \D\rho,
			& \rho \ll \pi,\\
			+\infty, & \text{otherwise}.
		\end{cases}
	\end{equation}
	The relative Fisher Information is,
	\[
	\FI(\rho \dvert \pi)
	\coloneqq \int \left\|
	\nabla \log \frac{\D\rho}{\D\pi}
	\right\|^2 \D\rho.
	\]
	
	We collect several useful and related formulas and observations in this section.
	\paragraph{Donsker-Varadhan variational principle.}
	For $\varphi \in (C_0(\R^d),\|\cdot\|_{\infty})$, \cite[Lemma 2.3]{donsker1976} implies,
	\begin{equation}\label{eq:dv}
		\log \int e^\psi \D\pi
		= \sup_{\rho \in \P(\R^d)}
		\left\{
		\int \psi \D\rho - \KL(\rho \dvert\pi)
		\right\}.
	\end{equation}
	It is well-known that the unique maximizer is given by,
	\[
	\D\rho
	= \frac{e^\psi}{\int e^\psi \D\pi}\D\pi.
	\]
	
	\paragraph{Chain rule for relative entropy.}
	Let $q,r \in \P(\R^d \times \R^d)$ admit the disintegrations
	\[
	q(\D x,\D y) = q^{X|Y}(\D x|y)q^Y(\D y), \qquad
	r(\D x,\D y) = r^{X|Y}(\D x|y)r^Y(\D y).
	\]
	The chain rule for relative entropy states that
	\[
	\KL(q \dvert r) = \KL(q^Y \dvert r^Y)
	+ \int \KL\left(
	q^{X|Y}(\cdot|y) \dvert r^{X|Y}(\cdot|y)
	\right) q^Y(\D y).
	\]
	\paragraph{Entropy functional.}
	For a probability measure $\nu$ and a nonnegative function $f$,
	the entropy functional is defined as
	\[
	\Ent_\nu(f)
	\coloneqq \int f \log f \D\nu
	- \left(\int f \D\nu\right)
	\log\left(\int f \D\nu\right).
	\]
	In particular, for $\rho \ll \nu$, one may recover the relative entropy,
	\[
	\Ent_\nu\left(\frac{\D\rho}{\D\nu}\right)
	= \KL(\rho \dvert \nu).
	\]
	\paragraph{Logarithmic Sobolev inequality.} We say that $\rho \in \P(\R^d)$ satisfies a logarithmic Sobolev inequality with parameter $\alpha >0$, or equivalently $\LSI(\alpha)$, if for all sufficiently smooth $f$,
	\begin{equation}\label{eq:LSI-ent}
		\Ent_\rho(f^2) \leq \frac{2}{\alpha} \int |\nabla f|^2 \D \rho.
	\end{equation}
	This is equivalent to requiring that, for $\mu \in \P(\R^d)$,
	\begin{equation}\label{eq:LSI-meas}
		\FI(\mu \dvert \pi)
		\ge
		2\alpha \KL(\mu\dvert \pi).
	\end{equation}
	In \cite{gross1975}, Gross established the connection between LSI and hypercontractivity. Namely, for a symmetric Markov semigroup $(P_t)_{t \geq 0}$ on $\R^d$ with stationary measure $\rho$,  $\rho$ satisfies $\LSI(\alpha)$ if and only if \(\|P_tf\|_{L^{q}(\rho)} \leq \|f\|_{L^p(\rho)}\) for test functions $f$, with $p>1,t >0$ and $1< q \leq e^{2\alpha t}(p-1) + 1 $.

	\subsection{Optimal transport}
	The $2$-Wasserstein distance writes,  
	\begin{equation}\label{eq:ot-def}
		\cW_2^2(\mu,\nu) \coloneqq \inf\limits_{\pi \in \Pi(\mu,\nu)} \int \|x-y\|^2 d \pi(x,y).
	\end{equation}
	Denoting the optimizer by $\pi_o$, it admits an expression as a deterministic coupling. More precisely, by Brenier's theorem \cite{brenier1991}, if one of the measures, say $\mu$, belongs to $\P^{ac}(\R^d)$, then the (unique) optimal coupling is induced by an optimal transport map $T_{\mu \raa \nu}:\R^d \raa \R^d$ that is the gradient of a convex function and satisfies $(T_{\mu \raa \nu})_{\#}\mu = \nu$, i.e., $\pi_o = (\id,T_{\mu \raa \nu})_{\#}\mu$ for some map $T_{\mu \raa \nu}:\R^d \raa \R^d$~\cite[Theorem 6.2.4]{AGS}.

	\paragraph{Kantorovich duality.} The so-called Kantorovich duality furnishes a dual interpretation to~\eqref{eq:ot-def}~\cite[Theorem 6.1.1 and 6.1.4]{AGS},
	\begin{equation}\label{eq:ot-dual}
		\cW_2^2(\mu,\nu)=\sup_{\varphi,\psi \in C_0(\R^d)} \left \{ \int \varphi(x) \D \mu(x) + \int \psi(y) \D \nu(y): \varphi(x) + \psi(y) \leq \|x-y\|^2 \right\}.
	\end{equation}
	The optimizers exist in $L^1(\mu) \times L^1(\nu)$, and are known as Kantorovich potentials. The potentials $\varphi_*(x)$ and $\psi_*(y)$ can be chosen to satisfy the relation,
	\[
	\psi_*(y) := \inf_x \left\{ \|x-y\|^2 - \varphi_*(x) \right\},
	\]
	and $\psi_*$ is said to be $\|x-y\|^2$-concave. A similar statement holds for $\varphi_*$. It is well known, e.g.,~\cite[Proposition 1.21]{santambrogio2015}, that the above implies that $x \mapsto \|x\|^2-\varphi_*(x)$ is convex, and similarly for $y \mapsto \|y\|^2 - \psi_*(y)$. Moreover, the optimal transport map is related to the Kantorovich potential~\cite[Theorem 1.17]{santambrogio2015},
	\begin{equation}\label{eq:ot-potential-reln}
		T_{\mu \raa \nu}(x) = x-\frac{\nabla \varphi_*(x)}{2}.
	\end{equation}
	In the present work, we will also be interested in scalings of \eqref{eq:ot-def},
	\[
	\frac{1}{2t} \cW_2^2(\mu,\nu) = \inf_{\pi \in \Pi(\mu,\nu)} \int \frac{1}{2t}\|x-y\|^2 \D\pi.
	\]
	The corresponding dual optimizers are denoted by $\varphi_t,\psi_t$. Defining the sup-Hopf-Lax semigroup, $Q_t \varphi:\R^d \mapsto \R$ by,
	\[
	(Q_t\varphi)(x)=\sup_y\left\{\varphi(y)-\frac{\|x-y\|^2}{2t}\right\},
	\]
	the infimal relation now writes as $\psi_t = -(Q_t \varphi_t)$. 
	We have the biconjugacy relation $\varphi_t = -Q_t(-Q_t \varphi_t).$ This implies the strong duality,
	\begin{equation}\label{eq:kant-dual}
		\inf_{\pi \in \Pi(\mu,\nu)} \int \frac{\|x-y\|^2}{2t}\D \pi(x,y) = \sup_{\varphi \in C_0(\R^d)} \int \varphi \D \mu - \int Q_t \varphi \D \nu.
	\end{equation}
	One can also relate the primal and dual optimizers, $(\pi_o,T_{\mu \raa \nu})$ and $(\varphi_t,\psi_t)$, as in \eqref{eq:ot-potential-reln},
	\begin{equation}\label{eq:pot-grad-ot}
		\begin{cases}
			\nabla \varphi_t (x) = \frac{x - T_{\mu \raa \nu}(x)}{t}, \qquad \mu\text{-a.s.} \\
			\nabla \psi_t(y) = \frac{y-T_{\nu \raa \mu}(y)}{t}, \qquad \nu \text{-a.s.}
		\end{cases}
	\end{equation}

	\paragraph{Wasserstein gradient.}
	Given $\mu \in \P^{ac}(\R^d)$ and $\Ff:\P^{ac}(\R^d) \raa \R$, we say that $\nabla_{W_2} \Ff(\mu) \in L^2(\mu)$ exists if, given an arbitrary continuity equation $\p_t \mu_t + \divv(\mu_tv_t) = 0$ with $\mu_0 = \mu$, $(\mu_t)_{t} \subset \P^{ac}(\R^d)$ and $v_t \in L^2(\mu_t)$, we have,
	\[
	\p_t|_{t=0} \Ff(\mu_t) = \langle \nabla_{W_2} \Ff(\mu), v_0 \rangle_{L^2(\mu)}.
	\]
	If $\Ff$ admits a first variation at $\mu$, we have, \[
	\nabla_{W_2} \Ff(\mu) = \nabla \delta \Ff(\mu).
	\]
	The interested reader is referred to \cite[Chapter 10]{AGS} for more details. Here, we only provide some useful formulas for functionals of relevance. For $\nu \in \P^{ac}(\R^d)$, let $\G(\mu) \coloneqq \frac12 \cW_2^2(\mu,\nu)$. We have, for $\mu \in \P^{ac}(\R^d)$,
	\begin{equation}\label{eq:w2-gradients}
		\nabla_{W_2} \G(\mu) = (\id - T_{\mu \raa \nu}), \qquad \nabla_{W_2} \KL(\mu \dvert \nu)  = \nabla \log \frac{\D \mu}{\D \nu},
	\end{equation}
	where the second equality is under the additional constraint that $\mu \ll \nu$.

	\section{General Hypercontractivity Result}\label{sec:hyp-lemma} 
	In this section, we record a general lemma on hypercontractivity. The proof follows the general strategy for proving hypercontractivity \cite{gross1975,bobkov_hypercontractivity_2001}: by differentiating (a functional of) the $L^p$ norm, we recover entropy, to which we may apply the logarithmic Sobolev inequality to obtain monotonicity properties of the functional. This will later be used to obtain hypercontractivity of forward/backward heat and sup Hopf-Lax semigroups for the contraction analyses for our dual variational schemes. Importantly, the results of \cite{gross1975} do not directly apply to the heat semigroup with non-uniform initilization.
	\begin{lemma} \label{lem:hypercontractivity}
		Let $\eta >0$, and for $s \in [0,\eta]$, let $u_s(x) \in C^1([0,\eta] \times \R^d)$, and $q_s \in C^1([0,\eta])$ be a positive and decreasing function. Let $(m_s)_{s\in[0,\eta]} \subset \P(\R^d)$, such that $m_s$ satisfies
		$\operatorname{LSI}(\alpha_s)$ for $\alpha_s>0$, and $I_s  \in C^1\big((0,\eta)\big) \cap C([0,\eta])$.
		We define,
		\begin{equation}\label{eq:hypercont-integrals}
			I_s=\int e^{q_su_s}\D m_s, \quad \Gamma(s)=\frac{1}{q_s}\log I_s .
		\end{equation}
		Assume that, for some nonnegative function $a_s $, we have (i) the relation,
		\begin{equation} \label{eq:condition}
			\frac{a_s}{q_s}+\frac{q_s'}{2\alpha_s} \geq 0,
		\end{equation}
		and (ii) the following differential
		identity,
		\begin{equation} \label{eq:Is}
			I_s'= q_s'\int u_s e^{q_su_s}\D m_s + a_s \int \|\nabla u_s\|^2 e^{q_su_s}\D m_s.
		\end{equation}
		Then, we obtain hypercontractivity,
		\[
		\left\|e^{u_0}\right\|_{L^{q_0}(m_0)} \le \left\|e^{u_\eta}\right\|_{L^{q_\eta}(m_\eta)}.
		\]
	\end{lemma}
	
	\begin{remark}
		In the lemma, we assume some regularity for $(I_s)_s$ and its derivative. These are assumed for simplicity and will be easily shown for cases of our interest.
	\end{remark}
	
	\begin{proof}
		From the definition of $\Gamma$ in \eqref{eq:hypercont-integrals}, using \eqref{eq:Is},
		\begin{align*}
			\Gamma'(s)
			&= -\frac{q_s'}{q_s^2}\log I_s + \frac{1}{q_s}\frac{I_s'}{I_s}\\
			&\stackrel{\eqref{eq:Is}}= \frac{q_s'}{q_s^2 I_s} \left(q_s \int u_se^{q_su_s}\D m_s - I_s \log I_s\right) + \frac{a_s}{q_s I_s} \int \|\nabla u_s\|^2e^{q_su_s}\D m_s \\
			&= \frac{q_s'}{q_s^2 I_s} \Ent_{m_s}(e^{q_su_s}) + \frac{a_s}{q_s I_s} \int \|\nabla u_s\|^2e^{q_su_s}\D m_s.
		\end{align*} 
		This recovers the well-known fact that derivatives of $L^p$ norms yield entropy. Using $\operatorname{LSI}$ and the fact that $q_s'<0$, we have,
		\begin{equation} \label{eq:master-Gamma-derivative}
			\Gamma'(s) \ge \left(\frac{q_s'}{2\alpha_s} + \frac{a_s}{q_s}\right) \frac1{I_s} \int \|\nabla u_s\|^2e^{q_su_s}\D m_s \geq 0,
		\end{equation}
		where the last equality is due to \eqref{eq:condition}. Hence, $\Gamma(0)\le \Gamma(\eta)$, which implies the result.
	\end{proof}
	
	\section{JKO Scheme}\label{sec:JKO}
	\subsection{Primal analysis}\label{sec:JKO-primal}
	In this section, we prove convergence of the JKO scheme \eqref{eq:jko-intro}. As we will need to consider a continuous-time interpolation between $\rho_k$ and $\rho_{k+1}$, we will equivalently study contraction of the proximal operator: given $\rho_0 \in \P^{ac}(\R^d), t>0$, consider the Wasserstein proximal operator  for relative entropy with respect to $\pi$,
	\begin{equation}\label{def:Phit}
		\rho_t \in \argmin_{\rho \in \P(\R^d)} \left\{ \KL(\rho\dvert\pi) + \frac{1}{2t} \cW_2^2(\rho,\rho_0) \right\} =: \argmin_{\rho \in \P(\R^d)} \Phi_t(\rho).
	\end{equation}
	Here, we recall that $\pi \in \P^{ac}(\R^d)$ satisfies $\LSI(\alpha)$. We first verify the existence and uniqueness of the minimizer.
	
	\begin{lemma}\label{lem:rhot-unique}
		There is a unique minimiser $\rho_t$ to \eqref{def:Phit}, such that $\rho_t \in \P^{ac}(\R^d)$.
	\end{lemma}
	
	\begin{proof}
		The existence and uniqueness of $\rho_t \in \P_{2}(\R^d)$ is implied by Theorem 4.1.2 in \cite{AGS}. Since $\KL(\rho_t\dvert \pi) < \infty$, it is also seen that $\rho_t \in \P^{ac}(\R^d)$.
	\end{proof}
	In this section, we will obtain the $\frac{1}{(1+\alpha t)^2}$-contraction of this map. While this was recently demonstrated in \cite{zhu2025convergence} for  general functionals on Wasserstein space, we provide an alternate proof for completeness in the special case of relative entropy. Another benefit will be that our strategy resembles that  utilized in the Euclidean setting  \cite[Theorem 9]{chen2022}. 
	
	We first observe a first-order optimality condition for the minimizer $\rho_t$, also demonstrated as part of Theorem 3.3 in \cite{zhu2025convergence}. 
	\begin{lemma}\label{lem:Euler-Lagrange}

		With $\pi,\rho_0 \in \P(\R^d)$ and $t>0$, let $\rho_t$ be the unique minimizer of \eqref{def:Phit}.
		Then, 
		\begin{equation}\label{eq:W2-FI}
			\frac{1}{t^2}\cW_2^2(\rho_t,\rho_0) = \FI(\rho_t\dvert\pi).
		\end{equation}
	\end{lemma}
	
	\begin{proof}
		Since \eqref{def:Phit} is an unconstrained problem, we set $\nabla_{W_2} \Phi_t(\rho_t) = 0$. Computing the Wasserstein gradient using the formulae in Section \ref{sec:prelim}, we obtain the first-order optimality condition,
		\begin{equation}\label{eq:jko-primal-foc}
			\nabla \log \frac{\D \rho_t}{\D \pi} = \frac{1}{t}(T_{\rho_t \raa \rho_0} - \id) \qquad 
			\rho_t\text{-a.e.}    
		\end{equation}
		This recovers Lemma 10.1.2 in \cite{AGS}. Then, squaring and integrating with respect to $\rho_t$ yields
		\[
		\FI(\rho_t\dvert\pi) = \int\left\|\nabla \log\!\left(\frac{\D \rho_t}{\D \pi}\right) \right\|^2 \D \rho_t
		=\frac{1}{t^2}\int \|T_{\rho_t \raa \rho_0}(x)-x\|^2  \D \rho_t(x)
		=\frac1{t^2}\cW_2^2(\rho_t,\rho_0).
		\]
	\end{proof}
	We define the value function associated to the proximal operator,
	\begin{equation}\label{eq:m-defn}
		m(t) \coloneqq \KL(\rho_t\dvert \pi) + \frac{1}{2t}\cW_2^2(\rho_0,\rho_t).
	\end{equation}
	We now prove the optimal contraction, recovering Theorem 3.3 from \cite{zhu2025convergence} via an Hamilton-Jacobi equation for $m(t)$ which appears as Lemma 3.1 in \cite{zhu2025convergence}.
	\begin{theorem}\label{thm:jko-primal-cont}  
		With $\pi, \rho_0 \in \P(\R^d)$ and $t>0$, let $\rho_t$ be the minimizer of \eqref{def:Phit}.
		Then,
		\[
		\KL(\rho_t \dvert \pi) \le  \frac{1}{(1+\alpha t)^2} \KL(\rho_0 \dvert \pi).
		\]
	\end{theorem}
	
	\begin{proof}
		Using \cite[Propositions 3.1, 3.3]{ambrosio_calculus_2014}, we have for $s \in [0,t]$, with at most countably many exceptions,
		\begin{equation}\label{eq:ddt}
			\begin{split}
				\frac{\D}{\D t}m(t)|_{t=s} = -\frac{1}{2s^2}\cW_2^2(\rho_s,\rho_0),
			\end{split}
		\end{equation}
		where $\rho_s \in \argmin_{\rho \in \P(\R^d)} \KL(\rho \dvert \pi) + \frac{1}{2s} \cW^2(\rho,\rho_0)$.
		Using the decomposition
		\(
		\frac{1}{2s^2}
		=
		\frac{\alpha}{2s(1+\alpha s)}
		+
		\frac{1}{2s^2(1+\alpha s)}
		\), we get,
		\begin{align*}
			\frac{\D}{\D s}m(s)
			&\stackrel{\eqref{eq:W2-FI},\eqref{eq:ddt}}=
			-\frac{\alpha}{2s(1+\alpha s)} \cW_2^2(\rho_s,\rho_0)
			-
			\frac{1}{2(1+\alpha s)} \FI(\rho_s \dvert \pi) \\
			&\stackrel{\eqref{eq:LSI-meas}}\le 
			-\frac{\alpha}{1+\alpha s}
			\left(
			\KL(\rho_s \dvert \pi)
			+
			\frac{1}{2s} \cW_2^2(\rho_s,\rho_0)
			\right)
			=
			-\frac{\alpha}{1+\alpha s} m(s).
		\end{align*}
		An application of Grönwall's inequality, e.g., \cite[Lemma B.6]{zhu2025convergence}, yields,
		\begin{equation}\label{ineq:mt}
			m(t)
			\le \frac{m(0)}{1+\alpha t} =
			\frac{1}{1+\alpha t}
			\,\KL(\rho_0 \dvert \pi).
		\end{equation}
		We also get a lower bound via the log-Sobolev inequality,
		\[
		m(t) \stackrel{\eqref{eq:m-defn} ,\eqref{eq:W2-FI}}= \KL(\rho_t \dvert \pi) + \frac{t}{2}\FI(\rho_t \dvert \pi) 
		\stackrel{\eqref{eq:LSI-meas}}\geq (1+\alpha t) \KL(\rho_t \dvert \pi).
		\]
		Combining the above bound and \eqref{ineq:mt} yields the result.
	\end{proof}
	\begin{remark}
		Note that the uniqueness of $\rho_t$ is given in Lemma \ref{lem:rhot-unique}.  In particular, we can overcome the difficulties introduced in Remark 3.4 of \cite{zhu2025convergence} regarding the application of the proof strategy adapted from \cite{chen2022}.
	\end{remark}
	\subsection{Dual analysis}\label{sec:jko-dual}
	For bounded $\varphi:\R^d \raa \R$, we recall the sup-Hopf-Lax semigroup, \(Q_t \varphi:\R^d \mapsto \R\), by,
	\[
	(Q_t\varphi)(x)=\sup_y\left\{\varphi(y)-\frac{\|x-y\|^2}{2t}\right\}.
	\]
	It is well-known that $(t,x) \mapsto Q_t \varphi(x) $ satisfies the Hamilton-Jacobi equation (in a suitable sense),
	\begin{equation}\label{eq:HJ}
		\begin{cases}
			\partial_t v = \frac{1}{2}\|\nabla v\|^2 \\
			v_0 = \varphi.
		\end{cases}
	\end{equation}
	We also define a proximal operator $G_t \varphi: \R^d \raa \R^d$ by,
	\begin{equation}\label{eq:arg-Hopf-lax}
		(G_t\varphi)(x)=\argmax_y\left\{\varphi(y)-\frac{\|x-y\|^2}{2t}\right\}.
	\end{equation}
	We now present the dual analogue to \eqref{def:Phit}: with $\varphi_0 \in C_0^b(\R^d),t>0$ and $\pi$ satisfying $\LSI(\alpha)$, a proximal step is given by,
	\begin{equation}\label{eq:JKO-dual-value}
		\varphi_t \in \argmax_{\varphi \in L^1(\rho_0)} \left\{ \int\varphi  \cdot e^{Q_t\varphi_0}\D \pi-  \log\int e^{Q_t\varphi} \D \pi \right\}.
	\end{equation}
	Defining $V$ to be the objective function above, we define the dual value function,
	\begin{equation}\label{eq:g-defn}
		g(t) = V(\varphi_t) = \max_\varphi V(\varphi).
	\end{equation}
	Also, for simplicity of analysis, we assume that $\varphi_0$ is chosen such that $\int e^{Q_t \varphi_0} \D \pi =1$ is normalized. 
	
	The following yields the optimality condition satisfied by $\varphi_t$: its concrete existence, which will turn out to be in terms of Kantorovich potentials, will be demonstrated in Section \ref{sec:jko-corr}.
	\begin{proposition}\label{prop:dual-JKO1}[First-order optimality condition for $\varphi_t$] The supremizer $\tilde{\varphi}_t$  of \eqref{eq:JKO-dual-value} satisfies the implicit optimality condition in $\varphi$,
		\begin{equation}\label{eq:jko-dual-foc}
			\big( \id - t \nabla \varphi)_{\#} e^{Q_t \varphi_0} \D \pi  = \frac{1}{Z(\varphi)}e^{Q_t \varphi}\pi,
		\end{equation}
		where $Z \coloneqq \int e^{Q_t \varphi} \D\pi$ is a normalizing constant.
		
	\end{proposition}
	\begin{proof}
		(1) Let \(Z(\varphi) \coloneqq  \int e^{Q_t \varphi} \D \pi\) denote a normalizing constant. By optimality of $\varphi_t$, the first variation of the unconstrained problem \eqref{eq:JKO-dual-value} evaluated at $\varphi_t$ vanishes along test functions $h$, 
		\begin{equation}\label{eq:dual-first-varn}
			0=\delta_{\varphi} V(\varphi)[h] = \lim_{\eps \raa 0}\frac{V(\varphi + \eps h) - V(\varphi)}{\eps}  
			= \int h \cdot e^{Q_t \varphi_0} \D \pi - \frac{d}{d\eps}|_{\eps = 0} \log Z(\varphi + \eps h).
		\end{equation}
		We compute the latter derivative,
		\begin{align}
			\frac{d}{d\eps}|_{\eps = 0} \log Z(\varphi + \eps h)
			&=  \frac{1}{Z(\varphi)} \cdot \int e^{Q_t \varphi} \cdot \delta_{\varphi} Q_t (\varphi)[h] \D \pi \nonumber \\
			&\stackrel{(1)}{=} \frac{1}{Z} \int e^{Q_t \varphi(x)} h(G_t\varphi(x)) \D\pi(x) 
			= \int h(y) \cdot \D \big( \big(G_t \varphi)_{\#} \frac{e^{Q_t \varphi} \pi}{Z} \big)(y),\label{eq:z-comp}
		\end{align}
		where, $(1)$ is obtained as follows: for $\eps \geq 0$, letting $x_\eps \equiv x_{\eps}(x) \coloneqq G_t (\varphi + \eps h)(x)$,
		\begin{align*}
			(\delta_{\varphi} Q_t \varphi_t)[h] &= \lim_{\eps \raa 0}\frac{Q_t (\varphi_t + \eps h) - Q_t (\varphi_t)}{\eps} \nonumber \\
			&= \lim_{\eps \raa 0} \frac{\big(\varphi_t(x_{\eps}) + \eps h(x_{\eps}) - \frac{1}{2t}\|x - x_{\eps}\|^2 \big) - \big( \varphi_t(x_0) - \frac{1}{2t}\|x-x_0\|^2 \big) }{\eps} \nonumber \\
			&= h(x_0) + \la \nabla \varphi_t(x_0), \dot{x}_0 \ra + \la \frac{x - x_0}{t}, \dot{x}_0 \ra = h(x_0). \label{eq:Qt-first-varn}
		\end{align*} 
		Hence, combining \eqref{eq:dual-first-varn} and \eqref{eq:z-comp} yields the following implicit optimality condition for $\varphi$, 
		\begin{equation}\label{eq:jko-dual-firstvarn}
			\begin{split}
				e^{Q_t \varphi_0}\D\pi = (G_t \varphi)_{\#} \frac{e^{Q_t \varphi}\pi}{Z(\varphi)}.
			\end{split}
		\end{equation}
		A simple computation shows that $(\id - t \nabla \varphi) \circ G_t \varphi = \id$, so we get,
		\[
		\big( \id - t \nabla \varphi)_{\#} (e^{Q_t\varphi_0}\pi)  = \frac{1}{Z(\varphi)}e^{Q_t \varphi}\pi.
		\]
	\end{proof}
	As a result, we recover the dual analogue of Lemma \ref{lem:Euler-Lagrange}.
	\begin{lemma}\label{lem:jko-dual-opt} With $\varphi_t,\varphi_0,t$ as in \eqref{eq:JKO-dual-value}, we have,
		\begin{equation}
			\frac{t}{2} \int \|\nabla (Q_t \varphi_t)\|^2 e^{Q_t \varphi_t} \D \pi = \int \varphi_t \cdot e^{Q_t \varphi_0} \D \pi - \int Q_t\varphi_t \cdot   e^{Q_t\varphi_t} \D \pi.
		\end{equation}
	\end{lemma}
	\begin{proof}
		Taking $h=\varphi_t$ in \eqref{eq:dual-first-varn} and using \eqref{eq:jko-dual-firstvarn}, which is satisfied by $\varphi =\varphi_t$, yields,
		\begin{equation}\label{eq:dual-w2fi-int}
			\delta_{\varphi} V(\varphi_t)[\varphi_t] =\int \varphi_t \cdot e^{Q_t \varphi_0}\D\pi- \int \varphi_t\big(G_t \varphi_t(x) \big) \cdot e^{Q_t \varphi_t} \D \pi = 0,
		\end{equation}
		where we assume that $Z = \int e^{Q_t \varphi_t}\D \pi=1$, for simplicity. Recall, by \eqref{eq:arg-Hopf-lax}, that 
		\[
		Q_t \varphi_t(x) = \varphi_t \big( G_t \varphi_t(x) \big) - \frac{\|x-G_t\varphi_t(x)\|^2}{2t}.
		\]
		Also, a simple computation shows that,
		\[
		\frac{G_t(x) - x}{t}=\nabla (Q_t \varphi_t).
		\]
		Rewriting \eqref{eq:dual-w2fi-int} by using these observations yields the desired equality,
		\begin{equation}
			\int \varphi_t e^{Q_t \varphi_0} \D \pi =  \int Q_t \varphi_t\cdot e^{Q_t \varphi_t} \D \pi + \frac{t}{2} \int \|\nabla (Q_t \varphi_t)\|^2 \cdot e^{Q_t \varphi_t} \D \pi.
		\end{equation}
	\end{proof}
	
	We also require the hypercontractivity property for the sup-Hopf-Lax semigroup.
	
	\begin{lemma}\label{lem:hp-JKO}
		For $\pi$ satisfying $\LSI(\alpha)$ and $\varphi\in C_0^b(\R^d)$,
		\begin{equation}\label{eq:HJ-hyper}
			\log\int e^{Q_t \varphi} \D \pi
			\ge \frac{1}{1+\alpha t}\log\int e^{(1+\alpha t)\varphi} \D \pi.
		\end{equation}
	\end{lemma}
	
	\begin{proof} We apply the general hypercontractivity lemma. Borrowing notation from Lemma \ref{lem:hypercontractivity},
		we take \(m_s=\pi, \quad u_s=Q_s \varphi, \quad q_s=1+\alpha(t-s), \quad 0 \leq s \leq t,
		\). The quantity $I_s \equiv \int e^{q_su_s} \D \pi \equiv \int e^{q_s \cdot Q_s \varphi} \D \pi$ satisfies \eqref{eq:Is} with $a_s \coloneqq \frac{q_s}{2}$,
		\[
		I_s^{\prime} =\frac{\D}{\D s} \int e^{q_s u_s} \D \pi =\int\left(q_s^{\prime} u_s+q_s \partial_s u_s\right) e^{q_s u_s} \D \pi  \stackrel{\eqref{eq:HJ}}=q_s^{\prime} \int u_s e^{q_s u_s} \D \pi+\frac{q_s}{2} \int\|\nabla u_s\|^2 e^{q_s u_s} \D \pi .
		\]
		Since $\pi$ satisfies $\LSI(\alpha)$, we see that \eqref{eq:condition} is satisfied,
		\[
		\frac{a_s}{q_s}+\frac{q_s'}{2\alpha_s} = \frac12 - \frac12 = 0.
		\]
		We thus prove that assumptions of Lemma \ref{lem:hypercontractivity} hold, and the claim follows.
	\end{proof}
	
	\begin{theorem}\label{thm:jko-dual-cont}
		With $\varphi_t,\varphi_0,t$ as in \ref{eq:JKO-dual-value}, we have,
		\[
		\Ent_{\pi}(e^{Q_t \varphi_t}) \leq \frac{1}{(1+\alpha t)^2} \Ent_{\pi}(e^{Q_t \varphi_0}).
		\]
	\end{theorem}
	
	\begin{proof}
		We have by Lemma \ref{lem:hp-JKO},
		\[
		g(t) \stackrel{\eqref{eq:HJ-hyper}}\leq \sup_{\varphi} \left\{ \int \varphi e^{Q_t \varphi_0} \D \pi - \frac{1}{1+\alpha t}\log \int e^{(1+\alpha t)\varphi} \D \pi\right\} = \frac{1}{1+\alpha t}\Ent_{\pi}(e^{Q_t\varphi_0}),
		\]
		with identity following from Donsker-Varadhan formula. We also obtain a lower bound,
		\begin{align*}
			g(t) &= \int \varphi_t e^{Q_t \varphi_0} \D \pi - \log \int e^{Q_t \varphi_t} \D \pi \\
			&= \int \varphi_t e^{Q_t \varphi_0} \D \pi - \int Q_t \varphi_t e^{Q_t \varphi_t} \D \pi + \int Q_t \varphi_t e^{Q_t \varphi_t} \D \pi - \log \int e^{Q_t \varphi_t} \D \pi  \\     &\stackrel{\text{Lem. }\ref{lem:jko-dual-opt}}= \frac{t}{2} \int \|\nabla Q_t \varphi_t\|^2 e^{Q_t \varphi_t} \D \pi + \Ent_{\pi}(e^{Q_t \varphi_t})  \\
			&\stackrel{\eqref{eq:LSI-ent}}\geq  (1+\alpha t) \Ent_{\pi}(e^{Q_t \varphi_t}).
		\end{align*}
		Combining these two bounds concludes the proof.
	\end{proof}
	
	\subsection{Correspondence}\label{sec:jko-corr}
	We recall some useful facts about the dual potential and its connection to optimal transport maps: see Section \ref{sec:prelim} for more details. In this section, we denote by $(\phi_t,\psi_t)$ the optimal pair for the dual problem \eqref{eq:ot-dual},
	\begin{equation}\label{eq:jko-w2-dual}
		\frac{1}{2t}\cW_2^2(\rho,\rho_t) = \int \phi_t(x) \D\rho(x) + \int \psi_t(y) d \rho_t(y).
	\end{equation}
	Specialized to our case, we have the relation,
	\begin{equation}\label{eq:potential-otmap}
		\begin{split}
			\nabla \phi_t(x) = \frac{x-T_{\rho \raa \rho_t}(x)}{t} \qquad \rho\text{-a.e. }x,  \\
			\nabla \psi_t(y) = \frac{y-T_{\rho_t \raa \rho}(y)}{t}\qquad 
			\rho_t\text{-a.e. } y.
		\end{split}
	\end{equation}
	
	We first establish the primal-dual correspondence and strong duality.

	\begin{proposition}\label{prop:dual-JKO} Assume $\pi$ satisfies $\LSI(\alpha)$. For the primal scheme, let $\rho_t,\rho_0,t,m(t)$ be as in \eqref{def:Phit}. For the dual scheme \eqref{eq:JKO-dual-value}, we take  $\varphi_0$ such that $\D\rho_0 \propto e^{Q_t \varphi_0}\D \pi$, and let $\varphi_t$ denote the dual optimizer. We let $(\phi_t,\psi_t)$ be Kantorovich potentials as in \eqref{eq:jko-w2-dual}. 
		\begin{enumerate}
			\item It holds that $\varphi_t=\phi_t$, i.e., the dual optimizer is precisely the Kantorovich potential. We also have the primal-dual correspondence,
			\begin{equation}\label{eq:rhot-dual}
				\D\rho_t = \frac{1}{Z}e^{Q_t \varphi_t} \D \pi = \frac{1}{Z} e^{-\psi_t} \D \pi.
			\end{equation}
			\item With $g(t)$ as in \ref{eq:g-defn}, we have strong duality, i.e., $m(t) = g(t)$.
		\end{enumerate}
	\end{proposition}
	\begin{proof} (1) We now show that choosing $\varphi \coloneqq \varphi_t$, the Kantorovich potential from $\rho_0$ to $\rho_t$, yields the solution to this equation. Indeed,
		\begin{equation}\label{eq:rhot-relation}
			\big( \id - t \nabla \varphi_t)_{\#} \rho \stackrel{\eqref{eq:potential-otmap}}{=} \rho_t  \stackrel{\eqref{eq:jko-primal-foc}}= \frac{1}{Z(\varphi_t)}e^{Q_t \varphi_t}\pi,
		\end{equation}
		where the latter equality follows by noting that $\eqref{eq:jko-primal-foc}$, using \eqref{eq:potential-otmap} and the relation $\psi_t = -(Q_t \varphi_t)$, is equivalent to $ \log \frac{\D \rho_t}{\D \pi} \propto Q_t \varphi_t$. This concludes the proof regarding optimality of $\varphi_t$.
		
		The primal-dual correspondence follows from the right-hand equality of \eqref{eq:rhot-relation}. 
		
		(2) Note that $g(t)$ can be written as a composite optimization problem,
		\begin{align*}
			g(t) &\stackrel{(1)}{=} \sup_{\varphi \in (C_0(\R^d),\|\cdot\|_{\infty})} \left\{ \int \varphi \cdot \D \rho_0 - \log \int e^{Q_t \varphi}  \D \pi \right\} \\
			&\stackrel{(2)}{=} \sup_{\psi \in (C_0(\R^d),\|\cdot\|_{\infty})}\left\{ - \log \int e^{-\psi} \D \pi -\int Q_t\psi \cdot \D \rho_0  \right\} 
			\stackrel{(3)}{=}  -\inf_{\psi \in (C_0(\R^d),\|\cdot\|_{\infty})} \left\{ \Theta(\psi) + \Xi(\psi) \right\},
		\end{align*}
		where $(1)$ is by definition, $(2)$ is via optimizing over the variable $\psi \coloneqq - Q_t \varphi$ and noting that $-Q_t(-Q_t\varphi) \geq \varphi$ and $Q_t$ maps $C_0(\R^d)$ into itself, and $(3)$ uses $\Theta\colon\psi\mapsto  \log \int e^{-\psi} \D \pi$ and $\Xi\colon \psi \mapsto \int Q_t \psi \cdot \D \rho_0$.

		Defined on $(C_0(\R^d),\|\cdot\|_\infty)$,  $\Theta,\Xi$ are convex, and finite at $0$, at which $\Theta$ is also continuous. Also, using Donsker-Varadhan,
		\[
		\log \int e^{-\psi} \D \pi = \sup_{\rho \in \P(\R^d)} \left\{- \int \psi \D\rho - \KL(\rho|\pi) \right\},
		\]
		and Kantorovich duality,
		\[
		G(\rho) \coloneqq\frac{1}{2t} \cW_2^2(\rho_0,\rho) = \sup_{\psi} \left\{ \int \psi \D\rho - \int (Q_t \psi) \D\rho_0 \right\}  
		\iff \int Q_t \psi \cdot  \D\rho_0 = \sup_{\rho} \left\{ \int \psi \D\rho -G(\rho) \right\},
		\]
		we have, 
		\[
		\Theta^*(-\rho) = \KL(\rho|\pi),
		\qquad
		\Xi^*(\rho) = G(\rho).
		\]
		Thus, we may use Fenchel-Rockafellar duality as in \cite[Theorem 1.9]{villani2016} to conclude,
		\begin{align*}
			g(t) &= - \inf_{\psi \in (C_0(\R^d),\|\cdot\|_{\infty}) } \left\{ \Theta(\psi) + \Xi(\psi) \right\} 
			= -\sup_{\rho \in \P(\R^d)} \left\{ -\Theta^*(-\rho) - \Xi^*(\rho) \right\} \\
			&= \inf_\rho \left\{ \KL(\rho \dvert \pi) + \frac{1}{2t} \cW_2^2(\rho_0,\rho) \right\}.
		\end{align*}
	\end{proof}
	
	We also show that the primal and dual decay coincide.
	\begin{lemma}
		Let $t>0$ and $\pi$ satisfy $\LSI(\alpha)$. Let $\rho_0 \in \P(\R^d)$ and $\varphi_0 \in C_b(\R^d)$, such that $\D\rho_0 \propto e^{Q_t \varphi_0}\D \pi$. With $\rho_t$ as in \eqref{def:Phit}, and  $\varphi_t$ be as in \eqref{eq:JKO-dual-value}, we have
		\[
		\KL(\rho_t \dvert \pi) = \Ent_{\pi}(e^{Q_t \varphi_t}) \leq \frac{1}{(1+\alpha t)^2} \Ent_{\pi}(e^{Q_t \varphi_0}) = \frac{1}{(1+\alpha t)^2} \KL(\rho_0 \dvert \pi).
		\]
	\end{lemma}
	\begin{proof}
		The first equality follows from \eqref{eq:rhot-dual}; the inequality from Theorem \ref{thm:jko-dual-cont}; and the last equality follows since $\D\rho_0 \propto e^{Q_t \varphi_0}\D \pi$. 
	\end{proof}

	\section{Proximal Sampler}\label{sec:ps}
	With $\pi$ as our target measure, satisfying $\LSI(\alpha)$, we define the lifted joint distribution,
	\begin{equation}\label{eq:lifted-pi}
		\Pi(x,y)=g_\eta(y-x)\pi(x),
	\end{equation}
	with $y$-marginal $\Pi^Y = g_\eta * \pi$, and conditional distributions $\Pi^{X|Y}(x|y) \propto \pi(x) g_\eta(y-x)$ and $\Pi^{Y|X}(y|x) = g_\eta(y-x)$. The proximal sampler is defined as follows: with $\rho_0^X \in \P^{ac}(\R^d)$, iterate,
	\begin{equation}
		\begin{split}\label{eq:prox-sampler}
			\rho_k^Y(y) &= \int \rho_k^X(x) \Pi^{Y|X}(y|x) \D x =  \int \rho_k^X(x) g_\eta(y-x) \D x = \rho_k^X * g_\eta, \\
			\rho_{k+1}^X(x) &= \int \rho_k^Y(y) \Pi^{X|Y}(x|y) \D y.
		\end{split}
	\end{equation}
	This yields a Gibbs sampling scheme for $\pi_{\eta}$: hence, we have weak convergence $\rho_k^X \raa \pi$, with quantitative rates given in \cite{lee2021,chen2022}.
	\subsection{Primal analysis}\label{sec:ps-primal}
	
	We present a general result regarding projections onto conditional manifolds of Wasserstein space. Using this, we will interpret the proximal sampler as an alternating Bregman projection scheme with respect to reverse $\KL$-divergence, understood in the sense of \cite{benamou_iterative_2014}.
	\begin{definition}
		With the joint distribution $\Pi(x,y) = g_\eta(y-x)\pi(x)$, we define two conditional constraint sets of $\P(\R^d \times \R^d)$ as those subsets that share a conditional distribution with $\Pi$. More precisely,
		\begin{equation}\label{eq:cond-subm-defn}
			\begin{split}
				\cM_Y \equiv \cM_Y(\pi,\eta)\coloneqq \{ \gamma \in \P^{ac}(\R^d \times \R^d): \gamma^{Y|X=x} = \Pi^{Y|X=x}, \gamma^X\text{-a.e. }x \}, \\
				\cM_X \equiv \cM_X(\eta) \coloneqq \{\gamma \in \P^{ac}(\R^d \times \R^d): \gamma^{X|Y=y} = \Pi^{X|Y=y}, \gamma^Y\text{-a.e. }y \} .
			\end{split}
		\end{equation}
	\end{definition}
	We have a simple lemma,  stating that reverse-KL projection upon a conditional constraint set disintegrates the reference measure with the universal conditional.
	\begin{lemma}
		\label{lem:conditional-proj} With $\Pi$ as in \eqref{eq:lifted-pi}, $\cM_X,\cM_Y$ as in \eqref{eq:cond-subm-defn} and a fixed reference $\sigma \in \P^{ac}(\R^d \times \R^d)$, we have,
		\[
		\argmin_{\gamma\in\cM_Y}\KL(\sigma\dvert \gamma)
		=\sigma^X(x) \Pi^{Y|X}(y|x)\propto\exp(-\frac{1}{2\eta}\|x-y\|^2) \sigma^X(x).
		\]
		Similarly,
		\[
		\argmin_{\gamma \in\cM_X}\KL(\sigma\dvert \gamma)
		=\sigma^Y(y)\Pi^{X|Y}(x| y) \propto \exp(-f(x) - \frac{1}{2\eta}\|x-y\|^2) \sigma^Y(y).
		\]
	\end{lemma}
	
	\begin{proof}	
		Let $\gamma\in\cM_Y$, so $\gamma(\D x,\D y)=\nu(\D x)\Pi^{Y|X}(\D y| x)$ for some $\nu \in \P^{ac}(\R^d)$.  By the chain rule for relative entropy,
		\[
		\KL(\sigma\dvert \gamma) =\KL(\sigma^X\dvert\nu)
		+\E_{\sigma^X} \left[\KL(\sigma^{Y|X} \dvert \Pi^{Y| X})\right].
		\]
		The second term is thus constant over $\gamma \in \cM_Y$.  The first term is minimized uniquely by $\nu=\sigma^X$.  This proves the first claim.  The proof for $\cM_Y$ is identical.
	\end{proof}
	\begin{definition}
		We define an alternating Bregman projection scheme in the sense of \cite{bregman1967}: with $Q_0^X \in \P^{ac}(\R^d \times \R^d)$ and $k \in \N_0$,
		\begin{equation}\label{eq:ps-joint}
			Q_k^Y= \argmin_{\gamma \in \cM_Y} \KL(Q_k^X \dvert \gamma), \qquad  
			Q_{k+1}^X= \argmin_{\gamma \in \cM_X} \KL(Q_{k}^Y\dvert \gamma).
		\end{equation}
		Let $q_k^X$ (resp. $q_k^Y$) denote $x$-marginal (resp. $y$-marginal) of $Q_k^X$ (resp. $Q_k^Y$). 
	\end{definition}
	
	It is straightforward to obtain, via Lemma \ref{lem:conditional-proj}, analytic expressions for these iterates,
	\begin{equation}
		\label{eq:ps-joint-exp} 
		\begin{split}
			\D Q_k^Y(x,y) &\propto g_\eta(y-x)  q_k^X(x) \in \cM_Y, \\
			\D Q_{k+1}^X(x,y) &\propto \exp(-f(x) - \frac{1}{2\eta}\|x-y\|^2) q_k^Y(y)\in \cM_X,
		\end{split}
	\end{equation}
	which implies equivalence to the proximal sampler, in the following sense.
	\begin{corollary}
		\begin{enumerate}
			\item Let $(Q_k^X,Q_k^Y)_k$ be iterates of the joint scheme $\eqref{eq:ps-joint}$, explicitly given by $\eqref{eq:ps-joint-exp}$. Then, if we run the marginal scheme \eqref{eq:prox-sampler} with $\rho_0 \coloneqq q_0^X$, we will obtain iterates $\rho_k^Y \equiv q_k^Y$ and $\rho_k^X \equiv q_k^X$.
			\item Conversely, let $(\rho_k^X,\rho_k^Y)_k$ be iterates of the marginal scheme \eqref{eq:prox-sampler}. Then, if we run the joint scheme \eqref{eq:ps-joint} with $Q_0^X \in \P(\R^d \times \R^d)$ having $x$-marginal $\rho_0^X$, we obtain the sequence of measures $\D Q_k^Y(x,y) \equiv g_\eta(y-x) \D \rho_k^X(x) $ and  $\D Q_{k+1}^X(x,y) \equiv \Pi^{X|Y}(x|y) \D \rho_k^Y(y) $ (up to normalizing constants).
		\end{enumerate}
	\end{corollary}
	Comparing this to Sinkhorn algorithm, which is alternating KL projections onto fixed marginal constraints, we may thus interpret the proximal sampler as alternating reverse-KL projections onto fixed conditional constraints.
	
	Our primal analysis now follows by observing a relation between relative entropy of the joint and marginal iterates.

	\begin{lemma}\label{lem:ps-joint-marginal-reln}
		For $k \geq 0$, we have the identities,
		\begin{equation}
			\begin{split}
				\KL(Q_k^Y \dvert \Pi) &= \KL(q_k^X \dvert \Pi^X), \\
				\KL(Q_{k+1}^X \dvert \Pi) &=  \KL(q_k^Y \dvert \Pi^Y).
			\end{split}
		\end{equation}
	\end{lemma}
	\begin{proof}
		For the first identity, we have,
		\[
		\KL(Q_k^Y \dvert \Pi) = \KL(q_k^X \dvert \Pi^X) + \E_{q_k^X} \bigg(\KL( g_{\eta}(Y-X)\dvert \Pi^{Y|X})  \bigg) = \KL(q_k^X \dvert \Pi^X) .
		\]
		Similarly for the second,
		\[
		\KL(Q_{k}^X \dvert \Pi) = \int \log \frac{\D Q_{k}^X}{\D \Pi} \D Q_{k}^X = \int \log \frac{\D q_k^Y}{\D \Pi^Y} \D Q_{k}^X = \KL(q_k^Y \dvert \Pi^Y).
		\]
	\end{proof}
	
	\begin{proposition}\label{prop:ps-primal-decay} With $Q_k^X,Q_k^Y$ as in \eqref{eq:ps-joint}, we have,
		\[
		\KL(Q_{k+1}^X \dvert \Pi) \le \frac{1}{1+\alpha \eta} \KL(Q_k^Y \dvert \Pi), \quad \KL(Q_k^Y \dvert \Pi) \le \frac{1}{1+\alpha \eta} \KL(Q_k^X \dvert \Pi).
		\]
	\end{proposition}
	\begin{proof}
		It follows from the relations to the marginal entropy in Lemma \ref{lem:ps-joint-marginal-reln}, and the marginal decay in \cite{chen2022} given by,
		\[ 
		\KL(q_k^Y \dvert \Pi^Y) \leq \frac{1}{1+\alpha \eta} \KL(q_k^X \dvert \Pi^X), \quad \KL(q_k^X \dvert \Pi^X) \leq \frac{1}{1+\alpha \eta} \KL(q_{k-1}^Y \dvert \Pi^Y).
		\]
	\end{proof}
	\subsection{Dual analysis}\label{sec:ps-dual}
	We work in the same setting as the previous section. Hence, recall that $\Pi(x,y) \propto \pi(x)g_\eta(x-y)$. With $(X,Y) \sim \Pi$, let $\sfB_\eta$ be given by $\sfB_\eta h(x) = \E[h(Y)|X=x]$, and $\sfF_\eta h(y) \coloneqq \E[h(X) |Y=y]$. These evaluate as,
	\[
	\sfB_\eta h(x) = \int h(y) g_\eta(y-x) \D y, \qquad 
	\sfF_\eta h(y) = \int h(x) \frac{\pi(x)g_\eta(y-x)}{(\pi * g_\eta)(y)} \D x.
	\]
	We present a useful connection between the two.
	
	\begin{lemma}[Adjoint relations]\label{lem:adjoints}
		Let $h,\varphi$ be test functions. We have,
		\[
		\la \varphi,\sfF_\eta h \ra_{L^2(\Pi^Y)} = \la \sfB_\eta \varphi, h \ra_{L^2(\Pi^X)}.
		\]
	\end{lemma}

	\begin{proof}
		Recalling that $\Pi^X = \pi$, we simply have,
		\begin{align*}
			\int _Y \varphi(y) \sfF_\eta h(y) \D \Pi^Y(y)=&\int_Y \varphi(y) \bigg( \int_X h(x) \cdot \frac{\pi(x) g_\eta(y-x)}{\pi * g_\eta(y)} \D x \bigg) \cdot \big(\pi * g_\eta(y)\big) \D y \\
			=& \int_X h(x) \int_Y \varphi(y) g_\eta(y-x) \D y \D \pi(x) 
			= \int_X h(x) \sfB_\eta \varphi(x) \D \pi(x).
		\end{align*}
	\end{proof}

	We now present our dual algorithm: having chosen $\varphi_0$, such that $\int e^{\varphi_0} \D \Pi^X = 1$, the iterates are given as alternating log-conditional expectations of each other,
	\begin{equation}\label{eq:ps-dual-exp}
		\psi_{k} = \log \sfF_\eta e^{\varphi_k}, \qquad 
		\varphi_{k+1} = \log \sfB_\eta e^{\psi_k}.
	\end{equation}
	The derivation of this scheme is postponed to Section \ref{sec:ps-corr}. For now, we study the entropy decay implied by it. We first interpret the algorithm as a maximization scheme.
	\begin{lemma}\label{eq:ps-dual-foc}
		The iterates satisfy,
		\begin{equation}\label{eq:ps-dual-max}
			\begin{split}
				\psi_k &= \argmax_{\psi} \left\{ \int \sfB_\eta \psi\cdot e^{\varphi_k} \D\Pi^X - \log  \int e^\psi \D \Pi^Y \right\}\\
				\varphi_{k+1}&=\argmax_{\varphi}\left\{ \int \sfF_\eta\varphi \cdot e^{\psi_k} \D \Pi^Y - \log \int e^\varphi \D\Pi^X \right\},
			\end{split}
		\end{equation}
		and are normalized,
		\begin{equation}
			\int e^{\psi_k} \D \Pi^Y = \int e^{\varphi_{k+1}} \D \Pi^X = 1 .
		\end{equation}
	\end{lemma}
	
	\begin{proof}
		Denote by $V$ the objective function maximized by $\psi_k$, and assume that $\varphi_k$ is given and normalized, such that $\int e^{\varphi_k} \D \Pi^x = 1$.
		Using Lemma \ref{lem:adjoints}, the objective writes as,
		\[
		V(\psi)
		= \int \psi\,\sfF_\eta e^{\varphi_k}\,\D\Pi^Y
		- \log \int e^\psi\,\D\Pi^Y.
		\]
		Setting the first variation of $V$ equal to zero yields the first-order optimality condition for $\psi_k$,
		\begin{equation}\label{eq:ps-dual-foc-exp}
			\frac{e^\psi}{\int e^\psi\,\D\Pi^Y}
			= \sfF_\eta e^{\varphi_k}.
		\end{equation}
		Letting $\psi_k = \log \sfF_\eta e^{\varphi_k}$, note that Lemma \ref{lem:adjoints} implies,
		\[
		\int \sfF_\eta e^{\varphi_k}\,\D\Pi^Y
		=
		\int e^{\varphi_k}\,\D\Pi^X
		=1,
		\]
		so that $\psi_k$ satisfies the relation \eqref{eq:ps-dual-foc-exp} in $\psi$. The proof for $\varphi_{k+1}$ is analogous. 
	\end{proof}
	For our contraction analysis, we require hypercontractivity of the forward and backward heat semigroup. These are captured by the following lemmas.
	\begin{lemma}\label{lem:hp-forward}
		For $\psi \in C_0^b(\R^d)$, we have,
		\begin{equation} \label{ineq:hp-forward}
			\frac1{1+\alpha \eta}\log\int e^{(1+\alpha \eta) \sfB_\eta \psi} \D \Pi^X
			\le
			\log\int e^{\psi} \D \Pi^Y.
		\end{equation}
	\end{lemma}
	
	\begin{proof} We borrow notation from Lemma \ref{lem:hypercontractivity}:
		for $0\le s\le \eta$, we let \(m_s \coloneqq \sfB_s \pi,
		u_s\coloneqq\sfB_{\eta-s}\psi,
		q_s\coloneqq\frac{1+\alpha \eta}{1+\alpha s}.
		\)
		Note that $\partial_s m_s=\frac12\Delta m_s$, $\partial_su_s=-\frac12\Delta u_s$. Hence,
		
		\begin{align*}
			I_s^{\prime} & =\frac{\D}{\D s} \int e^{q_s u_s} m_s \D x =\int\left(q_s^{\prime} u_s+q_s \partial_s u_s\right) e^{q_s u_s} \D m_s + \int e^{q_s u_s} \partial_s m_s \D x\\
			&=q_s^{\prime} \int u_s e^{q_s u_s} \D m_s - \frac{q_s}{2} \int e^{q_s u_s} \Delta u_s \D m_s + \frac12 \int e^{q_s u_s} \Delta m_s \D x \\
			&\stackrel{1}=q_s^{\prime} \int u_s e^{q_s u_s} \D m_s - \frac{q_s}{2} \int e^{q_s u_s} \Delta u_s \D m_s + \frac12 \int  \Delta e^{q_s u_s} \D m_s \\
			&= q_s^{\prime} \int u_s e^{q_s u_s} \D m_s + \frac{q_s^2}{2} \int\|\nabla u_s\|^2 e^{q_s u_s} \D m_s,
		\end{align*}
		where $(1)$ is due to integration by parts, and the last identity by simplification. Hence, \eqref{eq:Is} holds with $a_s=q_s^2/2$. We may also verify \eqref{eq:condition}: since $m_s$ satisfies LSI with rate $\alpha_s=\alpha/(1+\alpha s)$, e.g., \cite{chafai2004}, Corollary 3.1, and $q_s'=-\alpha_s q_s$, 
		\[
		\frac{a_s}{q_s}+\frac{q_s'}{2\alpha_s} = \frac{q_s}{2} - \frac{q_s}{2} = 0.
		\]
		Hence, assumptions of Lemma \ref{lem:hypercontractivity} hold, so we obtain  \eqref{ineq:hp-forward}. 
	\end{proof}

	\begin{lemma}
		\label{lem:hp-backward}
		For $\varphi \in C_0^b(\R^d)$, we have,
		\begin{equation}\label{ineq:hp-backward}
			\frac1{1+\alpha \eta}
			\log\int e^{(1+\alpha\eta)\sfF_\eta\varphi} \D \Pi^Y
			\le
			\log\int e^{\varphi} \D \Pi^X .
		\end{equation}
	\end{lemma}
	\begin{proof}
		Again borrowing notation from Lemma \ref{lem:hypercontractivity}, for $0 \le s \le \eta$, let \(
		m_s=\sfB_{\eta - s}\pi,
		u_s=\sfF_{\eta-s}\varphi
		=
		\frac{\sfB_{\eta-s}(\pi\varphi)}{\pi_{\eta-s}},
		q_s=1+\alpha(\eta-s)
		\). We start with,
		\[
		I_s' =
		\frac{\D}{\D s}\int e^{q_su_s}m_s \D x  = \int (q_s'u_s+q_s\partial_su_s)e^{q_su_s} \D m_s
		+ \int e^{q_su_s}\partial_s m_s \D x.
		\]
		Since $m_s$ is given by the backward heat flow, \( \partial_s m_s=-\frac12\Delta m_s\). We will show that,
		\begin{equation}\label{eq:backward-ratio-pde}
			\partial_su_s = -\frac12\Delta u_s - \nabla\log m_s\cdot\nabla u_s.
		\end{equation}
		
		Indeed, since \( u_s m_s = \sfB_{\eta-s}(\pi\psi) \), 
		the product \(u_s m_s\) also solves the backward heat equation,
		\[
		\partial_s(u_s m_s)
		=
		-\frac12\Delta(u_s m_s).
		\]
		Then, since $m_s$ solves the backward heat equation, we obtain,
		\[
		m_s\partial_su_s  -\frac12u_s\Delta m_s =
		-\frac12\Delta(u_s m_s) 
		= -\frac12 (m_s \Delta u_s + u_s \Delta m_s + 2 \nabla u_s \cdot \nabla m_s).
		\]
		Simplifying yields \eqref{eq:backward-ratio-pde}. Substituting the dynamics of $m_s$ and $u_s$ yields,
		\begin{align*}
			I_s' &= q_s'\int u_s e^{q_su_s} \D m_s
			-\frac{q_s}{2}\int e^{q_su_s}\Delta u_s \D m_s  
			-q_s\int e^{q_su_s}\nabla\log m_s\cdot\nabla u_s \D m_s
			-\frac12\int e^{q_su_s}\Delta m_s \D x  \\
			&= q_s'\int u_s e^{q_su_s} \D m_s
			-\frac{q_s}{2}\int e^{q_su_s}\Delta u_s \D m_s - q_s \int e^{q_s u_s} \nabla m_s \cdot u_s \D m_s +\frac{q_s}{2} \int e^{q_su_s} \nabla m_s \cdot \nabla u_s \D x \\
			&= q_s' \int u_s e^{q_s u_s} \D m_s + \frac{q_s}{2} \int \nabla (e^{q_s u_s} m_s) \cdot \nabla u_s \D x - \frac{q_s}{2} \int e^{q_su_s} \nabla m_s \cdot \nabla u_s \D x \\
			&= q_s' \int u_s e^{q_s u_s} \D m_s + \frac{q_s}{2} \int \|\nabla u_s\|^2 e^{q_s u_s} \D m_s.
		\end{align*}
		Hence, \eqref{eq:Is} holds with $a_s=q_s^2/2$. On the other hand, since $m_s = \pi * g_{\eta - s}$, it again follows from \cite{chafai2004}, Corollary 3.1, that it satisfies LSI with rate $(\frac1\alpha + \eta - s)^{-1} =: \alpha_{\eta - s}$. Using this, we check \eqref{eq:condition},
		\[
		\frac{a_s}{q_s}+\frac{q_s'}{2\alpha_s} = \frac{q_s}{2} - \frac{q_s}{2} = 0.
		\]
		Hence, we obtain \eqref{ineq:hp-backward}.
	\end{proof}
	We can now deduce the entropy dissipation.
	\begin{theorem}\label{thm:ps-dual-cont}
		Let $\{\varphi_k,\psi_k\}_{k}$ be the dual iterates as in \eqref{eq:ps-dual-exp}. Then,
		\[
		\Ent_{\Pi^Y}(e^{\psi_k})
		\leq \frac{1}{1+\alpha\eta}
		\Ent_{\Pi^X}(e^{\varphi_k}), \quad
		\Ent_{\Pi^X}(e^{\varphi_{k+1}})
		\leq \frac{1}{1+\alpha\eta}
		\Ent_{\Pi^Y}(e^{\psi_k}).
		\]
		Consequently,
		\begin{equation}
			\Ent_{\Pi^X}(e^{\varphi_{k+1}})
			\leq \frac{1}{(1+\alpha\eta)^2}
			\Ent_{\Pi^X}(e^{\varphi_k}).
		\end{equation}
	\end{theorem}
	
	\begin{proof}
		Note the following rewriting,
		\begin{align*}
			\Ent_{\Pi^Y}(e^{\psi_k}) 
			&\stackrel{\ref{eq:ps-dual-exp}}{=} \int \psi_k \cdot \sfF_\eta e^{\varphi_k} \D \Pi^Y \\
			&\stackrel{\text{Lem.}\ref{lem:adjoints}}{=}\int \sfB_\eta \psi_k \cdot e^{\varphi_k} \D \Pi^X - \log \int e^{\psi_k} \D \Pi^Y \\
			&\stackrel{\eqref{eq:ps-dual-max}}{=}\sup_{\psi}
			\left\{
			\int \sfB_\eta\psi\,e^{\varphi_k}
			\,\D\Pi^X
			-\log\int e^\psi\,\D\Pi^Y
			\right\}.
		\end{align*}
		Using Lemma \eqref{lem:hp-forward} on the right-hand side, we thus obtain,
		\begin{align*}
			\Ent_{\Pi^Y}(e^{\psi_k})&\leq \frac{1}{1+\alpha\eta}
			\sup_{\psi}
			\left\{
			\int (1+\alpha\eta)\sfB_\eta\psi\,
			e^{\varphi_k}\,\D\Pi^X
			-\log\int
			e^{(1+\alpha\eta)\sfB_\eta\psi}
			\,\D\Pi^X
			\right\}\\
			&\leq \frac{1}{1+\alpha\eta}
			\Ent_{\Pi^X}(e^{\varphi_k}),
		\end{align*}
		as desired. A similar rewriting and Lemma \ref{lem:hp-backward} imply the other inequality,
		\begin{align*}
			\Ent_{\Pi^X}(e^{\varphi_{k+1}})
			&= \sup_{\varphi}
			\left\{
			\int \sfF_\eta\varphi\,e^{\psi_k}
			\,\D\Pi^Y
			-\log\int e^\varphi\,\D\Pi^X
			\right\}\\
			&\leq \frac{1}{1+\alpha\eta}
			\sup_{\varphi}
			\left\{
			\int (1+\alpha\eta)\sfF_\eta\varphi\,
			e^{\psi_k}\,\D\Pi^Y
			-\log\int
			e^{(1+\alpha\eta)\sfF_\eta\varphi}
			\,\D\Pi^Y
			\right\}\\
			&\leq \frac{1}{1+\alpha\eta}
			\Ent_{\Pi^Y}(e^{\psi_k}).
		\end{align*}
		Combining the two inequalities yields the result.
	\end{proof}
	
	\subsection{Correspondence}\label{sec:ps-corr}
	We start this section by motivating the dual scheme \eqref{eq:ps-dual-exp},  equivalently given by \eqref{eq:ps-dual-max}, from the primal scheme \eqref{eq:prox-sampler}. To that end, we start with a useful expression for our reverse-$\KL$ minimization scheme
	\eqref{eq:ps-joint}.
	\begin{proposition}\label{prop:ps-dual-deriv}
		With $(Q_k^X,Q_k^Y)_k$ given as in \eqref{eq:ps-joint}, we have,
		\begin{equation}\label{eq:ps-dual-deriv-eqn}
			\begin{split}
				\inf_{\gamma \in \cM_Y} \KL(Q_k^X \dvert \gamma) &= \KL(q_{k-1}^Y \dvert \Pi^Y) -  \KL(q_k^X \dvert \Pi^X), \\
				\inf_{\gamma \in \cM_X} \KL(Q_k^Y \dvert \gamma) &= \KL(q_k^X \dvert \Pi^X) - \KL(q_k^Y \dvert \Pi^Y).
			\end{split}
		\end{equation}
	\end{proposition}
	\begin{proof}
		For the first identity, note by $\KL$ chain rule,
		\[
		\KL(Q_k^X \dvert \Pi) = \KL(q_k^X \dvert \Pi^X) + E_{q_k^X} \bigg[ \KL(q_k^{Y|X}\dvert\Pi^{Y|X}) \bigg],
		\]
		where $q_k^{Y|X}(\D |x) =  \frac{\D Q_k^X(x,y)}{\D q_k^X(x)}$. Simplifying the conditional KL yields,
		\[
		E_{q_k^X} \bigg[ \KL(q_k^{Y|X}\dvert\Pi^{Y|X}) \bigg] = \KL(Q_k^X \dvert Q_k^Y).
		\]
		Rearranging, we get
		\begin{align*}
			\inf_{\gamma \in \cM_Y} \KL(Q_k^X \dvert \gamma) &= \KL(Q_k^X \dvert Q_k^Y)  = \KL(Q_k^X \dvert \Pi) - \KL(q_k^X \dvert \Pi^X) \\
			&\stackrel{\text{Lem. }\ref{lem:ps-joint-marginal-reln}}{=}  \KL(q_{k-1}^Y \dvert \Pi^Y) - \KL(q_k^X \dvert \Pi^X).
		\end{align*}
		The second identity follows analogously, by demonstrating,
		\[
		\KL(q_k^X \dvert \Pi^X)\stackrel{\text{Lem.} \ref{lem:ps-joint-marginal-reln}}=\KL(Q_k^Y \dvert \Pi) = \KL(q_k^Y \dvert \Pi^Y) + \KL(Q_{k}^Y \dvert Q_{k+1}^X). 
		\]
	\end{proof}
	
	Applying the Donsker-Varadhan principle to the right-hand side of \eqref{eq:ps-dual-deriv-eqn}, we thus obtain a connection to dual subproblems,
	\[
	\inf_{\gamma \in \cM_Y} \KL(Q_k^X\dvert \gamma) = \KL(Q_k^X\dvert \Pi) - \sup_\varphi \left\{ \int \varphi \D q_k^X - \log \int e^\varphi \D\Pi^X \right\},
	\]
	\[
	\inf_{\gamma \in \cM_X} \KL(Q_k^Y \dvert\gamma ) = \KL(Q_k^Y \dvert \Pi) - \sup_\psi\left\{\int \psi \D q_k^Y - \log \int e^\psi\D \Pi^Y \right\}.
	\]
	Optimizers to these dual subproblems will now be shown to be equivalent to \eqref{eq:ps-dual-max}, which furnishes a scheme purely in terms of operations applied to the dual iterates, i.e., without appearance of the primal iterates $(q_k^X,q_k^Y)$.
	\begin{lemma}[Dual maximization scheme]
		Let $\varphi_0$ be given, and let $(\varphi_k,\psi_k)$ be solutions to the dual subproblems given by,
		\begin{equation}\label{eq:ps-dual-prob-start}
			\begin{split}
				\psi_k &= \argmax_\psi \left\{ \int \psi \D q_k^Y - \log \int e^\psi \D \Pi^Y \right\}, \\
				\varphi_{k+1} &= \argmax_{\varphi} \left\{\int \varphi \D q_{k+1}^X - \log \int e^\varphi \D \Pi^X \right\}.
			\end{split}
		\end{equation}
		Then, they also solve the ``autonomous" dual problems \eqref{eq:ps-dual-max}.
	\end{lemma}
	\begin{proof} To show this, we show equality of objective functions. For the objective maximized by $\psi_k$, note that,
		\begin{align*}
			\int \psi \D q_k^Y - \log \int e^\psi \D \Pi^Y &\stackrel{\eqref{eq:ps-marginal-corr}}{=} \int \psi e^{\psi_k} \D \Pi^Y - \log \int e^{\psi} \D \Pi^Y \\
			&\stackrel{\eqref{eq:ps-dual-exp}}{=} \int \psi \cdot \sfF_\eta e^{\varphi_k} \D \Pi^Y - \log \int e^\psi \D \Pi^Y 
			\\
			&\stackrel{\text{Lem.}\ref{lem:adjoints}}{=} \int \sfB_\eta \psi \cdot e^{\varphi_k} \D \Pi^X - \log \int e^\psi \D \Pi^Y.
		\end{align*}
		as desired. The second equality follows analogously.
	\end{proof}
	Having derived the dual scheme, we now depict its connection with the marginal and joint primal updates, $(q_k^X,q_k^Y)$ and $(Q_k^X,Q_k^Y)$. It is a well-known consequence of the Donsker-Varadhan principle, recorded in Section \ref{sec:prelim}, that the maximizers to \eqref{eq:ps-dual-prob-start} or equivalently \eqref{eq:ps-dual-exp}, are given by the logarithmic density ratio, 
	\begin{equation}\label{eq:ps-marginal-corr}
		\varphi_k = \log \frac{\D q_k^X}{\D \Pi^X}, \psi_k = \log \frac{\D q_k^Y}{\D \Pi^Y},
	\end{equation}
	up to additive constants.
	A consequence of this observation, combined again with the Donsker-Varadhan principle, is an equality of related entropy functionals,
	\begin{equation}\label{eq:ps-dual-marg-obj}
		\Ent_{\Pi^X}(e^{\varphi_k})  = \KL(q_k^X \dvert \Pi^X) = \sup_\varphi \left\{ \int \varphi \D q_k^X - \log \int e^\varphi \D\Pi^X \right\}.
	\end{equation}
	Similarly, $\Ent_{\Pi^Y}(\psi_k) = \KL(q_k^Y \dvert \Pi^Y)$. This establishes the correspondence between the primal and dual iterates and objectives. We can also express how the dual solutions relate to the lifted primal iterates $(Q_k^X,Q_k^Y)$.

	\begin{corollary}[Primal-dual correspondence]\label{cor:ps-corr} Given dual iterates $(\varphi_k,\psi_k)$ and primal iterates $(Q_k^X,Q_k^Y)$, we have,
		\[
		\D Q_k^Y(x,y) = e^{\varphi_k(x)} \D\Pi(x,y), \qquad
		dQ_{k+1}^X(x,y) = e^{\psi_{k}(y)} \D\Pi(x,y).
		\]
	\end{corollary}

	\begin{proof}
		Using equations \eqref{eq:ps-joint-exp} and \eqref{eq:ps-marginal-corr},
		\begin{align*}
			\D Q_k^Y(x,y) &\propto g_\eta(y-x) \D q_k^X(x) = e^{\varphi_k(x)} \D\Pi^X g_\eta(y-x) = e^{\varphi_k(x)} \D \Pi(x,y), \\
			\D Q_{k+1}^X(x,y) &\propto_y \exp\left(-f(x) - \frac{1}{2\eta}\|x-y\|^2\right) \D q_k^Y(y) = e^{\psi_k(y)} \D \Pi(x,y).
		\end{align*}
	\end{proof}

	We can now conclude that the primal and dual analyses coincide.
	
	\begin{lemma}
		With $Q_k^X,Q_k^Y$ as in \eqref{eq:ps-joint} and $\{\varphi_k,\psi_k\}_{k}$ as in \eqref{eq:ps-dual-exp}, we have,
		\begin{align*}
			\Ent_{\Pi^X}(e^{\varphi_k})&=\KL(Q_k^Y \dvert \Pi) \le \frac{1}{1+\alpha \eta} \KL(Q_k^X \dvert \Pi) = \frac{1}{1+\alpha \eta} \Ent_{\Pi^Y}(e^{\psi_{k-1}}), \\
			\Ent_{\Pi^Y}(e^{\psi_k}) &= \KL(Q_{k+1}^X \dvert \Pi) \leq \frac{1}{1+\alpha \eta} \KL(Q_k^Y \dvert \Pi) = \frac{1}{1+\alpha \eta} \Ent_{\Pi^X}(e^{\varphi_k}).
		\end{align*}
	\end{lemma}

	\begin{proof} 
		The equalities follow from
		\begin{align*}
			\Ent_{\Pi^X}(e^{\varphi_k})\stackrel{\text{1(a)}}{=}\KL(q_k^X \dvert \Pi^X) \stackrel{\text{2(a)}}{=} \KL(Q_k^Y \dvert \Pi), \\
			\Ent_{\Pi^Y}(e^{\psi_k}) \stackrel{\text{1(b)}}{=} \KL(q_k^Y \dvert \Pi^Y) \stackrel{\text{2(b)}}{=}\KL(Q_{k+1}^X \dvert \Pi), 
		\end{align*}
		where $1(a),(b)$ follow from reasoning in \eqref{eq:ps-dual-marg-obj} and $2(a),(b)$ follow from Lemma \ref{lem:ps-joint-marginal-reln}. On the other hand, the inequalities are implied by Proposition \ref{prop:ps-primal-decay}.
	\end{proof}
	
	\section{Conclusion}\label{sec:conclusion}
	
	We have developed dual formulations and convergence analyses for the JKO scheme and the proximal sampler. Despite their different variational structures, the two schemes admit a unified dual analysis based on the hypercontractivity of the Hopf-Lax semigroup and the forward and backward heat semigroups, respectively. We establish explicit primal-dual correspondences and recover identical contraction rates through independent primal and dual analyses.
	
	These results demonstrate the potential of extending duality-based techniques from finite dimensional optimization to Wasserstein space. A natural direction for future research is to extend our dual analysis to momentum-based sampling methods, such as underdamped Langevin algorithms and Hamiltonian Monte Carlo. A key challenge is to develop hypercontractivity estimates for discrete-time dynamics on phase space that capture their accelerated convergence behavior.
	
	\bibliographystyle{plain}
	\bibliography{ref}
	
\end{document}